\documentclass[11pt]{article}
\usepackage[T1]{fontenc}
\usepackage{lmodern}
\usepackage[margin=1in]{geometry}
\usepackage{amsmath,amssymb,amsthm,mathtools}
\usepackage{microtype,needspace}
\usepackage[colorlinks=true,linkcolor=blue,citecolor=blue,urlcolor=blue]{hyperref}
\hypersetup{pdftitle={Selection of the slowest disperser in a two-patch community},
pdfauthor={Yixiang Wu},pdfsubject={Global competitive exclusion in heterogeneous two-patch systems}}
\newtheorem{theorem}{Theorem}[section]
\newtheorem{lemma}[theorem]{Lemma}
\newtheorem{proposition}[theorem]{Proposition}
\newtheorem{corollary}[theorem]{Corollary}
\theoremstyle{remark}

\numberwithin{equation}{section}
\newcommand{\R}{\mathbb R}
\newcommand{\dd}{\mathrm d}
\title{Selection of the slowest disperser in a two-patch community}

\author{ Rachidi B. Salako\footnote{rachidi.salako@unlv.edu; Department of Mathematical Sciences, University of Nevada Las Vegas, Las Vegas, USA},  \qquad Yixiang Wu\footnote{yixiang.wu@mtsu.edu; Department of Mathematical Sciences, Middle Tennessee State University,
 Murfreesboro, Tennessee 37132, USA} \quad and \quad Shuwen Xue\footnote{sxue@niu.edu; School of Mathematical and Statistical Sciences, Northern Illinois University, DeKalb, IL 60115, USA. } 
 }
 
\date{}
\begin{document}
\maketitle
\begin{abstract}
We consider an n-species two-patch Lotka-Volterra competition model, where the species are identical except for the dispersal rates. Under the assumption that the resources are  spatially non-constant, we
prove that the species with the slowest dispersal rate drives the other species to extinction. 
The proof has three steps. First, we show that a minimal compact invariant set of the
system contains at most one
species. Second, we prove that the slowest viable species is uniformly
persistent. Finally, we combine these two facts, together with a local
stability computation, to obtain convergence of every solution.
\end{abstract}

\noindent\textbf{Keywords.} Slow dispersal; two-patch model; competitive
exclusion; invariant measure; persistence.

\medskip
\noindent\textbf{MSC 2020.} 34D23, 37B25, 92D25.

\section{Introduction}\label{sec:introduction}

How dispersal influences species competition  has long been a central question in spatial ecology.
Hastings~\cite{Hastings} showed that a slower disperser can
invade a faster one at equilibrium in a spatially
heterogeneous and time-independent environment. For two species that are identical except for the 
 diffusion rates in a reaction-diffusion Lotka-Volterra competition system with non-constant resource distribution, Dockery et al.\ \cite{DockeryEtAl} proved
that the slower diffuser excludes the faster one. 
To be more specific, they consider the following $n$-species reaction-diffusion competition system:
\[
\begin{cases}
\displaystyle \frac{\partial u_i}{\partial t}
=d_i\Delta u_i+u_i\left(m(x)-\sum_{j=1}^n u_j\right),
& x\in\Omega,\quad t>0,\\[5pt]
\displaystyle \frac{\partial u_i}{\partial\nu}=0,
& x\in\partial\Omega,\quad t>0,\\[5pt]
u_i(x,0)=u_{i,0}(x)\geq 0, & x\in\overline{\Omega},
\end{cases}
\qquad i=1,\ldots,N.
\]
Here $u_i(x,t)$ is the density of species~$i$, $\Omega\subset\R^m$ is a bounded domain with smooth boundary $\partial\Omega$ and
outward unit normal $\nu$, 
and $0<d_1<\cdots<d_N$ are the diffusion rates. Assuming that  the resource distribution 
 $m(x)$ is non-constant, Dockery et al.~\cite[Theorem~3.2]{DockeryEtAl} proved that the species $u_1$-only equilibrium is locally
asymptotically stable, and all other single-species equilibria are
unstable. Moreover if $N=2$, they further proved that the species $u_1$-only equilibrium is globally asymptotically stable. They conjectured that this is true for general $N$. 
The invasion advantage of the slower disperser is closely related to the
\emph{reduction principle}~\cite{Karlin1982, Altenberg1984,ChenShiShuaiWuSpectral}, which states that  the per capita growth rate
of a species when rare decreases with respect to its dispersal rate.

There have been considerable interests in the  study of this problem recently. Cantrell and Lam
\cite[Corollary~1.5]{CantrellLam} proved the selection of the slowest diffuser when the set of
diffusion rates is sufficiently close in Hausdorff distance to a fixed
pair of distinct positive rates. 
Lam and Lou \cite[Corollary~1.6]{LamLou} proved the same result when all diffusion rates
are greater than a threshold independent of the number of
species. Qi and Wang~\cite{QiWang} completely proved the three-species case for
arbitrary distinct diffusion rates. For the n-species case, Yan and
Lam~\cite{YanLam} used  Lyapunov functionals  to give sufficient conditions for selection of slowest diffuser in
terms of the equilibrium
of the slowest diffuser and the distribution of resource. However, in the temporally periodic environments, 
the faster diffuser may win the competition or the two species may
coexist when the competing species are identical except for diffusion rates  \cite{HutsonMischaikowPolacik,BaiHeNi}. It is also well-known that advection can alter the selection of dispersal rates even in time-independent environments. Cantrell et al.~
\cite{CantrellCosnerLouRapid,CantrellCosnerLouAdvection} showed that movement up the resource gradient can give the faster
diffuser a competitive advantage. When both species move up the resource gradient, Chen et al.~\cite{ChenLamLou} showed that
either the slower or the faster diffuser can be favored. Similar results have been reported in stream models, where
advection represents downstream drift (see, e.g.,
\cite{LouLutscher,LouZhou,LouXiaoZhou,ZhouDiffusion,ZhaoZhou,
LouZhaoZhou,LamLouLutscher}). For related results on
multispecies competition with advection, see He and
Zhou~\cite{HeZhou}.
% Lou and Zhou~\cite{LouZhou} obtained the same conclusion for a
% closed stream with no-flux boundary conditions. In this setting,
% the species with weaker downstream drift wins if the diffusion rates
% are equal~\cite{LouXiaoZhou} or if it also diffuses faster~\cite{ZhouDiffusion}.

% In a heterogeneous stream, Zhao and Zhou~\cite{ZhaoZhou} showed that
% competition between a purely diffusive species and one subject to
% drift can lead to coexistence or to exclusion of either species.
% When resources decrease downstream, Lou, Zhao, and
% Zhou~\cite{LouZhaoZhou} proved that the slower diffuser wins for
% sufficiently weak common drift and the faster diffuser for sufficiently
% strong common drift. For certain resource distributions that increase
% downstream, Lam, Lou, and Lutscher~\cite{LamLouLutscher} showed that
% an intermediate diffusion rate can be locally evolutionarily stable
% when diffusion and drift are both small and of the same order.
% For a multispecies system, He and Zhou~\cite[Theorem~2.1]{HeZhou}
% considered the case in which all species share the same ratio of
% advection to diffusion. They proved that all faster diffusers go extinct
% if the environment is spatially heterogeneous on average and all
% diffusion rates are sufficiently large.

Alongside reaction–diffusion models, patch models are also widely adopted to study the evolution of dispersal. Kirkland, Li, and Schreiber~\cite{KirklandLiSchreiber}
established a result on competitive advantage for slower dispersal in a
discrete-time model. In a
source-sink model, Cantrell, Cosner, and Lou~\cite{CantrellCosnerLou}
showed that a sedentary population can exclude dispersing competitors. 
Chen et al.~\cite[Theorem~5.8]{ChenShiShuaiWuSpectral} proved an
analogue of the two-species result of Dockery et al.~\cite{DockeryEtAl}
for a patch model in which movement need not be symmetric.
In particular, they considered the following two species competition model in $k\geq 2$ patches 
\[
\begin{aligned}
 u_i'&=\rho_u\sum_{j=1}^k a_{ij}u_j+u_i(p_i-u_i-v_i),\\
 v_i'&=\rho_v\sum_{j=1}^k a_{ij}v_j+v_i(p_i-u_i-v_i),
\end{aligned}
\qquad i=1,\ldots,k.
\]
Here $u_i$ and $v_i$ denote the population densities of two competing species in patch~$i$,
$p_i$ is the population growth rate,
$0<\rho_u<\rho_v$ are the movement rates, and $a_{ij}\geq 0$, $i\ne j$ is the degree of movement from patch $j$ to $i$. The movement matrix
$A=(a_{ij})$ is assumed to be irreducible with zero column sums. The authors in \cite{ChenShiShuaiWuSpectral} proved that species $u$ will out-compete species $v$. Again, this result is only proved for the two species competition model, and whether it holds for $N-$competing species remains unknown. Similarly, for two competing species in stream environment with an advective movement, either the faster and slower dispersal rate can be favor in evolution \cite{ChenLiuWu,ChenShiShuaiWuAdvective,LiuChen}

% For two species competing along a chain of identical patches in an
% inland stream, Chen, Liu, and Wu~\cite[Corollary~1]{ChenLiuWu} proved
% that the faster random disperser wins when the two species have the
% same positive drift rate. When their random dispersal rates are equal,
% the species with weaker downstream drift excludes its competitor.
% Chen et al.
% \cite[Corollary~4.8]{ChenShiShuaiWuAdvective} obtained the same conclusions
% for a stream flowing into a lake when both species can persist alone.
% In an inland stream where carrying capacities decrease downstream,
% the strength of the
% common drift can determine which species wins. Liu and Chen
% \cite[Theorem~3.6]{LiuChen} showed that the slower disperser wins for
% sufficiently weak drift and the faster disperser for sufficiently
% strong drift. For a chain of patches with equal resources and spatially
% varying drift, Chen, Liu, and Wu~\cite[Theorems~2.1 and~2.3]{ChenLiuWuVarying}
% showed that the outcome depends on how the drift rates $q_i$ vary
% downstream. When both species can persist alone, the faster disperser
% wins if the increments $q_i-q_{i-1}$ decrease downstream, and the
% slower disperser wins if they increase, with $q_0=0$.

In this paper, we will consider the evolution of dispersal in an n-species two-patch Lotka-Volterra competition model. We establish the two-patch analogue of the conjecture of Dockery et al.~\cite{DockeryEtAl} and show that the slowest disperser excludes all other species under symmetric dispersal between patches. In two-species Lotka--Volterra competition models, the comparison
principle implies that the solution semiflow is monotone with respect
to a suitable order \cite{Hess1991,HsuSmithWaltman, Smith1995}. Then the theory of monotone dynamical systems then often allows one to
determine the global dynamics from the existence/nonexistence of
coexistence equilibria and the local stability of the semitrivial
equilibria.
This theory plays an important role in proving the result that the slower dispersal wins the competition \cite{DockeryEtAl,ChenShiShuaiWuSpectral}.
However, for competition systems with $N\geq 3$ species, such a theory is generally not available, and the global dynamics of the model is more difficult to study. In this paper, to prove global convergence in the multispecies case, we adopt a novel approach by using dynamical system argument to study the minimal invariant set of the system and prove that it only involves one species. 

The rest of the paper is organized as follows. In section 2, we state the main results; some preliminary results are established in section 3; In section 4, we use a dynamical system argument to show that any minimal set of the system contains at most one species. Finally, in section 5, we prove that slowest  species is uniformly persistent and out-compete the other species. 

\section{Main result}
We ask whether the slowest species initially present in a community
of $N\ge1$ species can persist and excludes all
other species. We study this question in a two patch scenario:
\begin{equation}\label{eq:full-two-system}
\begin{aligned}
 x_i'&=d_i(y_i-x_i)+x_i\left(r_+-\sum_{j=1}^N x_j\right),\\
 y_i'&=d_i(x_i-y_i)+y_i\left(r_--\sum_{j=1}^N y_j\right),
 \qquad i=1,\ldots,N.
\end{aligned}
\end{equation}
Here, $(x_i, y_i)$ is the density of species $i$ for $i=1, 2, \dots, N$ at two patches, 
$r_+$ and $r_-$ are the intrinsic growth
rates at the two patches, and $d_i$ is the movement rate of species $i$ between the two patches in either direction.  Throughout the paper, we always assume
\begin{equation}\label{eq:full-two-resources}
 0<d_1<\cdots<d_N,\qquad r_+,r_-\in\R,\qquad r_+>r_-.
\end{equation}

We always assume that the initial data are nonnegative, i.e., $x_i(0)\ge 0$ and $y_i(0)\ge 0$ for all $i=1, 2,\dots, N$. Then by comparison principle, $x_i(t)\ge 0$ and $y_i(t)\ge 0$ for all $t\ge 0$. That is to say, system \eqref{eq:full-two-system} is invariant in  $\R_{\ge0}^{2N}$.

For a single species with dispersal rate $d$, the governing equations are 
\begin{equation}\label{eq:scalar}
\begin{aligned}
 x'&=d(y-x)+x(r_+-x),\qquad\\
 y'&=d(x-y)+y(r_--y).
\end{aligned}
\end{equation}
Linearizing it  at  the trivial equilibrium $(0, 0)$, we can see that its stability is determined by the
matrix 
$$
\begin{pmatrix} r_+-d&d\\ d&r_--d\end{pmatrix},
$$ whose largest
eigenvalue is
\begin{equation}\label{eq:origin-growth}
 \kappa(d)=\frac{r_++r_-}{2}-d+\sqrt{d^2+\Delta^2},
\end{equation}
where 
\[
 \Delta:=\frac{r_+-r_-}{2}>0.
\]

We recall the following standard result on the single-species system (see, e.g., \cite{ChenShiShuaiWuSpectral}).
\begin{lemma}\label{lem:scalar-alternative}
For $d>0$, the single-species system \eqref{eq:scalar} 
has a unique positive equilibrium $U_d$ when $\kappa(d)>0$, and every
nonzero nonnegative solution converges to it. When $\kappa(d)\le0$,
every nonnegative solution converges to zero.
\end{lemma}

We call species $j$ \emph{viable} if $\kappa(d_j)>0$. When $\kappa(d)>0$,
let $U_d=(U_{d,+},U_{d,-})$ be the unique positive equilibrium of the
single-species system. The following is the main result of the paper. 

\Needspace{13\baselineskip}
\begin{theorem}[Global selection or extinction]\label{thm:full-two-patch}
Assume \eqref{eq:full-two-resources}. For any nonnegative, nonzero initial
state, let
\[
 k=\min\{i:x_i(0)+y_i(0)>0\}
\]
be the index of the slowest species that is initially present.
If $\kappa(d_k)\le0$, all species converge to zero.
If $\kappa(d_k)>0$, then
\[
 (x_k(t),y_k(t))\longrightarrow U_{d_k},\qquad
 (x_j(t),y_j(t))\longrightarrow(0,0)\quad\text{for every }j\ne k.
\]
Thus the slowest initially present species excludes every competitor
whenever it is viable.
\end{theorem}

\begin{corollary}\label{cor:nonnegative-mean}
If $r_++r_-\ge0$ and $r_+>r_-$, every nonzero initial community converges
to the positive single-species equilibrium of its slowest initially
present species.
\end{corollary}
\begin{proof}
Since $\Delta>0$, we have $\sqrt{d^2+\Delta^2}>d$. Hence
\eqref{eq:origin-growth} is positive for every $d>0$ when
$r_++r_-\ge0$, and Theorem~\ref{thm:full-two-patch} applies.
\end{proof}

\noindent\textbf{Conventions and notation.}
 We write $s_i=x_i+y_i$ for the total density of species
$i$, and $\sigma=\sum_i s_i$ for the total density of the community.

Let $E_0$ denote the trivial equilibrium of \eqref{eq:full-two-system}. For $1\le j\le N$ with $\kappa(d_j)>0$, let $E_j$ be the equilibrium  of
\eqref{eq:full-two-system} in which species $j$ is at $U_{d_j}$ and all
other species are zero.

\section{Preliminaries}\label{sec:scalar}

\subsection{Invasion order}

For convenience, let $b_+,b_-\in\R$ and $d>0$. Then the matrix
\[
 A(d;b_+,b_-)=\begin{pmatrix} b_+-d&d\\ d&b_--d\end{pmatrix}
\]
is symmetric with positive off-diagonal entries. By Perron--Frobenius Theorem, its largest eigenvalue is
simple, has a strictly positive eigenvector, and is the only eigenvalue
with a nonnegative eigenvector. Solving the quadratic
characteristic equation gives the larger eigenvalue
\begin{equation}\label{eq:spectral-reduction}
 \Lambda(d;b_+,b_-)
 =\frac{b_++b_-}{2}-d+
   \sqrt{d^2+\left(\frac{b_+-b_-}{2}\right)^2}.
\end{equation}
If $b_+\ne b_-$, differentiation with respect to $d$ gives
\[
 \frac{\partial\Lambda}{\partial d}
 =-1+\frac{d}{\sqrt{d^2+((b_+-b_-)/2)^2}}<0,
\]
so $\Lambda$ is strictly decreasing in $d$. If $b_+=b_-$, then
$\Lambda$ equals the common value and does not depend on $d$.
Since $r_+\ne r_-$ and $\kappa(d)=\Lambda(d;r_+,r_-)$, the function
$\kappa$ is strictly decreasing. We remark that the monotonicity of $\Lambda$ is true for a large class of matrices, which is  the reduction principle studied in \cite{Karlin1982, Altenberg1984,ChenShiShuaiWuSpectral}. 

% We use the following standard result on the single-species system.
% \begin{lemma}\label{lem:scalar-alternative}
% For $d>0$, the single-species system \eqref{eq:scalar} 
% has a unique positive equilibrium $U_d$ when $\kappa(d)>0$, and every
% nonzero nonnegative solution converges to it. When $\kappa(d)\le0$,
% every nonnegative solution converges to zero.
% \end{lemma}
% This is contained in \cite[proof of Theorem 5.1, p.~668]{ChenShiShuaiWuSpectral}.
% It applies here because the exchange term is irreducible for $d>0$ and each
% per-capita growth function $r_\pm-u$ is strictly decreasing in $u$ and
% negative for $u$ large; in particular, arbitrary real $r_\pm$ are allowed,
% and the threshold case $\kappa(d)=0$ is included. (It is also an instance of
% the general theory of cooperative, strictly sublinear systems.) We only
% need the case $\kappa(d)>0$ here, since the case $\kappa(d)\le0$ is proved
% independently in Case~1 of the proof of Theorem~\ref{thm:full-two-patch}.

The next lemma shows that $E_0$ and $E_j$, $1\le j\le N$, are the only equilibria and determines
which species can invade each of them.
\begin{lemma}\label{lem:equilibria}
The only nonnegative equilibria of \eqref{eq:full-two-system} are $E_0$
and  $E_j$  (it exists only when $\kappa(d_j)>0$) for $1\le j\le N$.
Moreover, suppose that $\kappa(d_j)>0$ and let $i\ne j$. The linearization
of \eqref{eq:full-two-system} at $E_j$ contains the decoupled subsystem
\[
\begin{pmatrix}\phi'\\ \psi'\end{pmatrix}
=A(d_i;b_+,b_-)\begin{pmatrix}\phi\\ \psi\end{pmatrix}\quad \text{with}
\quad b_\pm=r_\pm-U_{d_j,\pm},
\]
where $\phi$ and $\psi$ are the perturbations of $x_i$ and $y_i$. The largest
eigenvalue of $A(d_i;b_+,b_-)$ is positive if $d_i<d_j$ and negative if
$d_i>d_j$.
\end{lemma}
\begin{proof}
Let $(x,y)\in \mathbb{R}^{2N}$ be a nonnegative equilibrium with $x=(x_1, \dots, x_N)$ and $y=(y_1, \dots, y_N)$. If $x_i=0$, the equation for $x_i$
gives $d_iy_i=0$, so $y_i=0$. Similarly if $y_0=0$, then we must have $x_i=0$. Hence a present species is positive in both patches.

Let
\[
 b_+=r_+-\sum_i x_i,\qquad b_-=r_--\sum_i y_i .
\]
Then each present species $i$ satisfies $A(d_i;b_+,b_-)(x_i,y_i)^{T}=0$,
so $A(d_i;b_+,b_-)$ has a strictly positive null vector. By the
Perron--Frobenius theorem, it is an eigenvector corresponding with the largest eigenvalue zero. So,
\[
 \Lambda(d_i;b_+,b_-)=0\quad\text{for every present species }i.
\]

We claim $b_+\ne b_-$. Indeed, suppose $b_+=b_-$. Then
$\Lambda=b_+$, so $b_+=b_-=0$. The equation $A(d_i;0,0)(x_i,y_i)^T=0$ gives
$x_i=y_i$ for each present species, so $\sum_ix_i=\sum_iy_i$. But
$b_+=b_-=0$ means $\sum_ix_i=r_+$ and $\sum_iy_i=r_-$, contradicting
$r_+>r_-$.

Since $b_+\ne b_-$, $\Lambda(\,\cdot\,;b_+,b_-)$ is strictly decreasing, so
it cannot vanish at two different rates. As the $d_i$ are distinct, at
most one species is present at an equilibrium. A nonzero equilibrium with exactly one
present species $j$ is a positive equilibrium of
\eqref{eq:scalar} with $d=d_j$. By Lemma~\ref{lem:scalar-alternative}
this requires $\kappa(d_j)>0$ and equals $U_{d_j}$. This proves the first
claim.

At $E_j$, the argument above proves $b_+\ne b_-$ for
$b_\pm=r_\pm-U_{d_j,\pm}$, and $\Lambda(d_j;b_+,b_-)=0$. 
% %For an absent
% species $i$, the terms $-x_i^2$ and $-y_i^2$ are quadratic, so the
% linearization of its equations at $E_j$ is $A(d_i;b_+,b_-)$. 
By strict
monotonicity of $\Lambda$ in $d$, we have
$\Lambda(d_i;b_+,b_-)>\Lambda(d_j;b_+,b_-)=0$ if $d_i<d_j$ and
$\Lambda(d_i;b_+,b_-)<0$ if $d_i>d_j$.
\end{proof}

\subsection{Positivity and a priori bounds}

\begin{lemma}\label{lem:bounds}
The following statements hold:
\begin{itemize}
\item[{\rm (i)}] The nonnegative orthant $\R_{\ge0}^{2N}$ is forward invariant under
\eqref{eq:full-two-system}. 
\item[{\rm (ii)}] If $x_i(0)=y_i(0)=0$, then $x_i(t)=y_i(t)=0$ for all
$t>0$. If $x_i(0)>0$ or $y_i(0)>0$, then $x_i(t)>0$ and $y_i(t)>0$ for all $t>0$. 

\item[{\rm (iii)}] Fix $B>2\max\{r_+,0\}$.  Every solution with nonnegative initial
state exists for all $t\ge0$ and enters, in finite time, the set
\[
 \mathcal B=\Bigl\{\text{nonnegative states with }\sigma\le B\Bigr\},
\]
which is compact and forward invariant.
\end{itemize}
\end{lemma}
\begin{proof}
(i) When $x_i=0$ we have $x_i'=d_iy_i\ge0$, and similarly for $y_i$.
Thus the system is quasi-positive, and the nonnegative orthant is
forward invariant. 

(ii) If $x_i=y_i=0$ at some time, then the solution
with species $i$ identically zero solves the equations. So by uniqueness of solutions,
$x_i(t)=y_i(t)=0$ for all $t\ge 0$. 

Next, with loss of generality, suppose $y_i(0)>0$.
 On any compact time interval, $x_i'\ge-cx_i$
and $y_i'\ge-cy_i$ for some constant $c$. So, $y_i(t)>0$ for all $t>0$. Then by the $x_i$ equation, we have $x_i'\ge-cx_i+d_iy_i$ and so $x_i(t)>0$ for $t>0$.

(iii) Summing \eqref{eq:full-two-system} over all $i$, the dispersal terms
cancel and
\begin{align*}
 \sigma'
 &=r_+\sum_i x_i+r_-\sum_i y_i
       -\left(\sum_i x_i\right)^2-\left(\sum_i y_i\right)^2\\
 &\le r_+\sigma-\frac12\sigma^2 .
\end{align*}
Here we used $r_-<r_+$ and $\sum_iy_i\ge0$ for the first terms, and
$u^2+v^2\ge\frac12(u+v)^2$ for the last. If $\sigma\ge B$, then
$\sigma'\le-\sigma(\sigma/2-r_+)\le-B(B/2-r_+)<0$. Hence $\sigma$
cannot blow up, solutions exist for all $t\ge0$, $\mathcal B$ is forward
invariant, and every solution enters $\mathcal B$ in finite time.
\end{proof}

\subsection{Minimal sets and invariant measures}\label{sec:prelim-minimal}

Let $\varphi_t$, $t\ge0$, denote the semiflow on $\R_{\ge0}^{2N}$ induced by solutions of 
\eqref{eq:full-two-system}. A set $A\subset\R_{\ge0}^{2N}$ is called
\emph{invariant} if $\varphi_t(A)=A$ for every $t\ge0$. A \emph{minimal set}
is a nonempty compact invariant set containing no nonempty compact invariant
proper subset. If $A$ is a compact invariant set, then the solution through
every $\xi\in A$ extends to all $t\in\R$ and stays in $A$. Hence $\varphi_t$,
$t\in\R$, is a continuous flow on $A$. Equilibria and
periodic orbits are examples of minimal sets. 

First, we record some facts about the
minimal sets needed later.

\begin{lemma}\label{lem:minimal-facts}
Let $M$ be a minimal set of \eqref{eq:full-two-system}.
\begin{enumerate}
\item[\textup{(a)}] \emph{(Existence.)} The $\omega$-limit set of every
solution in $\mathcal B$ is nonempty, compact and invariant, and every
nonempty compact invariant set contains a minimal set.
\item[\textup{(b)}] \emph{(Density of orbits.)} For every $\xi\in M$, the
forward orbit $\{\varphi_t\xi:t\ge0\}$ is dense in $M$.
\item[\textup{(c)}] \emph{(Extrema along orbits.)} If $G$ is
continuously differentiable on a neighbourhood of $M$ and
$G|_M$ attains its minimum (or maximum) at $\xi\in M$, then
$\frac{\dd}{\dd t}G(\varphi_t\xi)|_{t=0}=0$.
\end{enumerate}
\end{lemma}
\begin{proof}
(a) This is standard. See, e.g., \cite{Hale}.

(b) The $\omega$-limit set of $\xi$ is a nonempty compact invariant subset
of $M$. Since $M$ is minimal, it equals $M$. Every point of $M$ is therefore a limit of
points of the forward orbit.

(c)Suppose that $G|_M$ attains its minimum at $\xi\in M$ (the proof of maximum is similar). Let
$g(t)=G(\varphi_t\xi)$ for $t\in\R$. Since $\varphi_t$, $t\in\R$, is a flow on $M$, we have $\varphi_t\xi\in M$
for every $t\in\R$. Therefore $g(t)\ge\min_MG=G(\xi)=g(0)$. Thus $g$ has a minimum at the interior point $t=0$
of its domain $\R$. Since $G$ is continuously differentiable and $t\mapsto\varphi_t\xi$ solves
\eqref{eq:full-two-system}, $g$ is differentiable. Hence $g'(0)=0$.
\end{proof}

Invariant measures are the tool we use to average along the dynamics. Let $K$
be a compact metric space and let $\Phi_t:K\to K$, $t\ge0$, be a continuous
semiflow. A Borel probability measure $\nu$ on $K$ is called
\emph{invariant} (for $\Phi$) if
\[
 \nu\bigl(\Phi_t^{-1}(B)\bigr)=\nu(B)\qquad
 \text{for every Borel set }B\subset K\text{ and every }t\ge0 .
\]
This is equivalent to (see, e.g., \cite[Chapter~1]{Walters})
\begin{equation}\label{eq:invariance-functions}
 \int_K G\circ\Phi_t\,\dd\nu=\int_K G\,\dd\nu
 \qquad\text{for every bounded Borel }G:K\to\R\text{ and every }t\ge0 .
\end{equation}
If $\Phi_t$ is the restriction of a flow to a compact invariant set, then
$\Phi_t$ is a homeomorphism with inverse $\Phi_{-t}$, and
\eqref{eq:invariance-functions} also holds for $t<0$. We write
$\langle G\rangle=\int_K G\,\dd\nu$ when the measure is clear from the context.
For example, the unit point mass at an equilibrium is invariant. If $\xi$ lies
on a periodic orbit of period $P>0$, then the measure
$\nu(B)=\frac1P\bigl|\{t\in[0,P]:\varphi_t\xi\in B\}\bigr|$ is invariant, and
$\langle G\rangle$ is the time average of $G$ over one period. The
\emph{support} $\operatorname{supp}\nu$ of $\nu$ is the set of points of $K$
all of whose neighbourhoods have positive measure. It is closed and has full
measure. A sequence of Borel probability measures $\mu_n$ on $K$
\emph{converges weakly} to a Borel probability measure $\mu$ if
$\int_K\psi\,\dd\mu_n\to\int_K\psi\,\dd\mu$ for every continuous
$\psi:K\to\R$. Every sequence of Borel probability measures on a compact metric
space has a weakly convergent subsequence \cite[Chapter~6]{Walters}.

For $\xi\in K$ and $T>0$, the \emph{occupation measure} $\mu_T^\xi$ is defined by
\[
 \mu_T^\xi(B)=\frac1T\,\bigl|\{t\in[0,T]:\ \Phi_t\xi\in B\}\bigr|
 \qquad\text{for every Borel set }B\subset K,
\]
the fraction of the time interval $[0,T]$ that the trajectory of $\xi$ spends
in $B$. It is the image of the normalized Lebesgue measure $\frac1T\dd t$ on
$[0,T]$ under the continuous map $t\mapsto\Phi_t\xi$. In particular,
$\mu_T^\xi$ is a Borel probability measure on $K$, and
\begin{equation}\label{eq:occupation-integral}
 \int_K\psi\,\dd\mu_T^\xi=\frac1T\int_0^T\psi(\Phi_t\xi)\,\dd t
 \qquad\text{for every bounded Borel }\psi:K\to\R .
\end{equation}

Invariant measures always exist.

\begin{theorem}[{Krylov--Bogolyubov \cite{KrylovBogolyubov}; see also
\cite[Chapter~6]{Walters}}]\label{thm:krylov-bogolyubov}
Every continuous semiflow on a nonempty compact metric space has an invariant
Borel probability measure. More precisely, for every sequence $\xi_n\in K$ and
every sequence $T_n\to\infty$, the occupation measures $\mu_{T_n}^{\xi_n}$ have
a weakly convergent subsequence, and every weak limit is invariant.
\end{theorem}
\begin{proof}
The existence of a weakly convergent subsequence holds because $K$ is a
compact metric space. Let $\mu$ be the weak limit of a subsequence, which we
still denote by $\mu_n=\mu_{T_n}^{\xi_n}$. Fix a continuous $\psi:K\to\R$ and
$\tau\ge0$, and let $n$ be so large that $T_n\ge\tau$. By
\eqref{eq:occupation-integral} applied to $\psi\circ\Phi_\tau$, the semigroup
property $\Phi_\tau\circ\Phi_t=\Phi_{t+\tau}$, and the substitution
$t\mapsto t-\tau$,
\[
 \int_K\psi\circ\Phi_\tau\,\dd\mu_n
 =\frac1{T_n}\int_0^{T_n}\psi(\Phi_{t+\tau}\xi_n)\,\dd t
 =\frac1{T_n}\int_\tau^{T_n+\tau}\psi(\Phi_t\xi_n)\,\dd t .
\]
Subtracting $\int_K\psi\,\dd\mu_n=\frac1{T_n}\int_0^{T_n}\psi(\Phi_t\xi_n)\,\dd t$,
the integrals over the common interval $[\tau,T_n]$ cancel, and
\[
 \int_K\psi\circ\Phi_\tau\,\dd\mu_n-\int_K\psi\,\dd\mu_n
 =\frac1{T_n}\int_{T_n}^{T_n+\tau}\psi(\Phi_t\xi_n)\,\dd t
 -\frac1{T_n}\int_0^{\tau}\psi(\Phi_t\xi_n)\,\dd t .
\]
Each integral on the right is at most $\tau\|\psi\|_\infty$ in absolute value,
so
\[
 \left|\int_K\psi\circ\Phi_\tau\,\dd\mu_n-\int_K\psi\,\dd\mu_n\right|
 \le\frac{2\tau\|\psi\|_\infty}{T_n}\longrightarrow0
 \qquad\text{as }n\to\infty .
\]
Since $\psi\circ\Phi_\tau$ and $\psi$ are continuous, weak convergence gives
$\int_K\psi\circ\Phi_\tau\,\dd\mu=\int_K\psi\,\dd\mu$. The left side equals
$\int_K\psi\,\dd(\mu\circ\Phi_\tau^{-1})$. Thus the Borel probability measures
$\mu\circ\Phi_\tau^{-1}$ and $\mu$ have the same integral against every
continuous function on $K$. By the uniqueness part of the Riesz representation
theorem, $\mu\circ\Phi_\tau^{-1}=\mu$. As $\tau\ge0$ is arbitrary, $\mu$ is
invariant.
\end{proof}

On a minimal set, every invariant measure charges every open set. This is
well known and we include the short proof for reader's convenience.

\begin{corollary}\label{cor:full-support}
Every minimal set $M$ carries an invariant Borel probability measure, and every
such measure $\nu$ satisfies $\operatorname{supp}\nu=M$.
\end{corollary}
\begin{proof}
Existence follows from Theorem~\ref{thm:krylov-bogolyubov} applied to
the flow restricted to $M$. Each $\varphi_t$ is a
homeomorphism of $M$ preserving $\nu$, so
$\varphi_t(\operatorname{supp}\nu)=\operatorname{supp}\nu$. Thus
$\operatorname{supp}\nu$ is a nonempty compact invariant subset of $M$ and
equals $M$.
\end{proof}

The averaging identity used in Section~\ref{sec:minimal} is the following.

\begin{lemma}[Averages of derivatives vanish]\label{lem:invariant-measures}
Let $M$ be a minimal set, let $\nu$ be an invariant Borel probability measure
on $M$, and let $F$ be continuously differentiable on a neighbourhood of $M$.
For $\eta\in M$ let
\[
 LF(\eta)=\frac{\dd}{\dd s}F(\varphi_s\eta)\Big|_{s=0}=\nabla F(\eta)\cdot X(\eta)
\]
be the derivative of $F$ along the flow, where $X$ is the vector field given by
the right side of \eqref{eq:full-two-system}. Then $\int_M LF\,\dd\nu=0$.
\end{lemma}
\begin{proof}
The function $LF$ is continuous on $M$. Fix $T>0$ and compute $\int_M(F\circ\varphi_T-F)\,\dd\nu$ in two ways.
First, \eqref{eq:invariance-functions} with $G=F$ and $t=T$ shows that it
equals $0$.
Second, since $t\mapsto\varphi_t\xi$ solves \eqref{eq:full-two-system}, the
chain rule gives
$\frac{\dd}{\dd t}F(\varphi_t\xi)=\nabla F(\varphi_t\xi)\cdot X(\varphi_t\xi)
=LF(\varphi_t\xi)$, so by the fundamental
theorem of calculus
\[
 F(\varphi_T\xi)-F(\xi)=\int_0^T LF(\varphi_t\xi)\,\dd t\qquad\text{for every }\xi\in M.
\]
The map $(t,\xi)\mapsto LF(\varphi_t\xi)$ is continuous and bounded on
$[0,T]\times M$, so Fubini's theorem applies, and
\eqref{eq:invariance-functions} with $G=LF$ gives
\begin{align*}
 \int_M(F\circ\varphi_T-F)\,\dd\nu
 &=\int_M\!\int_0^T LF(\varphi_t\xi)\,\dd t\,\dd\nu(\xi)\\
 &=\int_0^T\!\!\int_M LF(\varphi_t\xi)\,\dd\nu(\xi)\,\dd t\\
 &=\int_0^T\!\!\int_M LF\,\dd\nu\,\dd t\\
 &=T\int_M LF\,\dd\nu .
\end{align*}
Comparing the two computations gives $\int_M LF\,\dd\nu=0$, which is the claim.
\end{proof}

\section{Exclusion of coexistence on minimal sets}\label{sec:minimal}

In this section, we always assume that $M\ne\{0\}$ is a minimal set of \eqref{eq:full-two-system}. We show that at most one
species is present on $M$.

\subsection{Species present on a minimal set}

\begin{lemma}\label{lem:positivity-on-M}
Let $M\ne\{0\}$ be a minimal set of \eqref{eq:full-two-system} and let $I$ be the set of species that
are present at some point of $M$. Then $I\ne\emptyset$, and for each $i\in I$
there is $c>0$ with $x_i,y_i\ge c$ on $M$. Species outside $I$ are
absent at every point of $M$.
\end{lemma}
\begin{proof}
For each $i$, the set $\{x_i=y_i=0\}$ is invariant in both time
directions (see the proof of Lemma~\ref{lem:bounds}), so its intersection
with $M$ is a compact invariant subset of $M$. By minimality, this
intersection is empty or equal to $M$. Thus species $i$ is either absent on
all of $M$, or present at every point of $M$. If no species were present
then $M=\{0\}$, so $I\ne\emptyset$.

Let $i\in I$ and suppose, say, $x_i=0<y_i$ at some $\xi\in M$. Then
$x_i'=d_iy_i>0$ at $\xi$, so $x_i<0$ at times slightly before $0$ along the
orbit through $\xi$. This orbit lies in $M$ and hence in the nonnegative
orthant, a contradiction. Hence both $x_i$ and $y_i$ are positive at every
point of $M$, and compactness gives a positive lower bound.
\end{proof}

\subsection{Coordinates and basic identities}

We now work on a minimal set $M\ne\{0\}$ of \eqref{eq:full-two-system} with its set $I$ of present species.
Define the quantities
\begin{equation}\label{eq:full-two-coordinates}
 \begin{aligned}
 h&=\frac12\left(\sigma-r_+-r_-\right),\qquad
 e=\Delta-\frac12\sum_i(x_i-y_i),\\
 \theta_i&=\frac12\log\frac{x_i}{y_i}\quad\text{for }i\in I.
 \end{aligned}
\end{equation}
Here $h$ is the excess of the mean population density over the mean
resource, and $e$ is half the difference between the two patchwise
per-capita growth rates. Indeed,
\begin{equation}\label{eq:growth-rates}
 r_+-\sum_i x_i=-h+e,\qquad
 r_--\sum_i y_i=-h-e.
\end{equation}
The quantity $\theta_i$ is defined where both components of species $i$ are
positive (in particular on $M$ for $i\in I$). It has the same sign as
$x_i-y_i$, and 
$$
\tanh\theta_i=(x_i-y_i)/(x_i+y_i).
$$
We regard $h$, $e$, $\theta_i$, $s_i$ and $\sigma$ as functions of the state
$\xi\in\R_{\ge0}^{2N}$. On $M$, they are continuous (with $i\in I$ for $\theta_i$), and hence bounded and
$\nu$-integrable for every Borel probability measure $\nu$ on $M$. Along a
solution we write $h(t)=h(\varphi_t\xi)$, and similarly for the other
quantities.

\begin{lemma}\label{lem:identities}
Along solutions of \eqref{eq:full-two-system},
\begin{align}
 \bigl(\log s_i\bigr)'&=-h+e\tanh\theta_i,
 \qquad\theta_i'=e-d_i\sinh(2\theta_i),\label{eq:full-two-filters}\\
 (x_i-y_i)'&=e\,s_i-(h+2d_i)(x_i-y_i),
 \label{eq:full-two-difference}\\
 h'&=-\tfrac12\sigma\,h+e(\Delta-e),
 \label{eq:full-two-environment}\\
 e'&=-\tfrac12\sigma\,e+h(\Delta-e)+\sum_i d_i(x_i-y_i).
 \label{eq:e-equation}
\end{align}
\end{lemma}
\begin{proof}
By \eqref{eq:growth-rates},
$s_i'=x_i(-h+e)+y_i(-h-e)=-hs_i+e(x_i-y_i)$; this is the first identity in
\eqref{eq:full-two-filters}. Subtracting the two equations of species $i$
gives \eqref{eq:full-two-difference}. For $\theta_i$,
\[
 \theta_i'=\frac12\left(\frac{x_i'}{x_i}-\frac{y_i'}{y_i}\right)
 =\frac12\Bigl[d_i\Bigl(\frac{y_i}{x_i}-\frac{x_i}{y_i}\Bigr)+2e\Bigr]
 =e-d_i\sinh(2\theta_i),
\]
since $y_i/x_i=e^{-2\theta_i}$ and $x_i/y_i=e^{2\theta_i}$.
Next, $h'=\frac12\sigma'=\frac12\sum_is_i'
=-\frac12\sigma h+\frac12e\sum_i(x_i-y_i)$, and
$\sum_i(x_i-y_i)=2(\Delta-e)$ by definition of $e$; this gives
\eqref{eq:full-two-environment}. Finally,
$e'=-\frac12\sum_i(x_i-y_i)'$, which equals, by
\eqref{eq:full-two-difference},
$-\frac12e\sigma+\frac12h\sum_i(x_i-y_i)+\sum_id_i(x_i-y_i)$; using
$\sum_i(x_i-y_i)=2(\Delta-e)$ again gives \eqref{eq:e-equation}.
\end{proof}

\subsection{A positive invariant average}

The next lemma gives a strictly positive average. It holds even when the
resource mean is negative.
\begin{lemma}\label{lem:full-two-averages}
Let $M\ne\{0\}$ be a minimal set of \eqref{eq:full-two-system} with set of present species $I$. Let
$\nu$ be an invariant probability measure on $M$ with
$\operatorname{supp}\nu=M$ (see Corollary~\ref{cor:full-support}).
Write $\langle F\rangle=\int_M F\,\dd\nu$. Then
\begin{equation}\label{eq:full-two-positive-average}
 \langle h\rangle
 =\langle e\tanh\theta_i\rangle
 =2d_i\langle\sinh^2\theta_i\rangle>0\qquad\text{for every }i\in I,
\end{equation}
and
\begin{equation}\label{eq:full-two-positive-input-average}
 \left\langle e-\frac{e^2}{\Delta}\right\rangle
 =\frac{\langle\sigma h\rangle}{2\Delta}
 \ge\frac{\langle h\rangle\langle\sigma\rangle}{2\Delta}>0.
\end{equation}
\end{lemma}
\begin{proof}
Fix $i\in I$. By Lemma~\ref{lem:positivity-on-M}, $x_i$ and $y_i$ are
positive on a neighbourhood of $M$, so $\log s_i$ and $\log\cosh\theta_i$ are
continuously differentiable there. By \eqref{eq:full-two-filters} and the
identity $\sinh(2\theta)\tanh\theta=2\sinh^2\theta$, along every solution in
$M$ and at every time,
\begin{align*}
 (\log s_i)'&=-h+e\tanh\theta_i,\\
 (\log\cosh\theta_i)'&=\tanh\theta_i\,\theta_i'
 =e\tanh\theta_i-2d_i\sinh^2\theta_i .
\end{align*}
Evaluating at $t=0$ along the solution starting at $\xi\in M$, we obtain, in
the notation of Lemma~\ref{lem:invariant-measures},
\[
 L(\log s_i)=-h+e\tanh\theta_i,\qquad
 L(\log\cosh\theta_i)=e\tanh\theta_i-2d_i\sinh^2\theta_i
 \qquad\text{on }M.
\]
By Lemma~\ref{lem:invariant-measures}, the $\nu$-averages of these functions
vanish:
\[
 0=-\langle h\rangle+\langle e\tanh\theta_i\rangle,\qquad
 0=\langle e\tanh\theta_i\rangle-2d_i\langle\sinh^2\theta_i\rangle .
\]
These two identities are the equalities in
\eqref{eq:full-two-positive-average}. In particular,
$\langle h\rangle=2d_i\langle\sinh^2\theta_i\rangle\ge0$.

To see that $\langle h\rangle>0$, suppose $\langle h\rangle=0$. Then
$\langle\sinh^2\theta_i\rangle=0$ for each $i\in I$. Since $\nu$ has full
support in $M$ and $\theta_i$ is continuous, $\theta_i\equiv0$ on $M$.
Then $\theta_i'\equiv0$, and the equation for $\theta_i$ gives $e\equiv0$ on
$M$. On the other hand, $\theta_i\equiv0$ for all $i\in I$ means
$x_i=y_i$ for all present species, and the definition of $e$ gives
$e=\Delta>0$, a contradiction.

For \eqref{eq:full-two-positive-input-average}, apply
Lemma~\ref{lem:invariant-measures} to $h$ and use
\eqref{eq:full-two-environment}:
$0=-\frac12\langle\sigma h\rangle+\langle e(\Delta-e)\rangle$.
Dividing by $\Delta$ gives the equality. Next, since $\sigma=2h+r_++r_-$,
\begin{align*}
 \langle\sigma h\rangle-\langle h\rangle\langle\sigma\rangle
 &=2\langle h^2\rangle+(r_++r_-)\langle h\rangle
   -\langle h\rangle\bigl(2\langle h\rangle+r_++r_-\bigr)\\
 &=2\bigl(\langle h^2\rangle-\langle h\rangle^2\bigr),
\end{align*}
which is nonnegative by the Cauchy--Schwarz inequality. Finally, we have $\langle h\rangle>0$ and
$\langle\sigma\rangle>0$ (the total population is positive on $M\ne\{0\}$),
which proves the last inequality.
\end{proof}

\subsection{A point with a prescribed sign pattern}

Positive averages do not by themselves produce a point where $h$ and all
$\theta_i$ are simultaneously positive. We obtain such a point by
studying the smallest of these quantities.

\begin{lemma}\label{lem:full-two-augmented-minimum}
Every minimal set $M\ne\{0\}$ of \eqref{eq:full-two-system}, with set of present species $I$, contains a
point $\xi$ at which, simultaneously,
\[
 h(\xi)>0,\qquad e(\xi)>0,\qquad \theta_i(\xi)>0\ \text{ for every }i\in I.
\]
\end{lemma}
\begin{proof}
Let
\[
 w=\min\Bigl(\frac{h}{\Delta},\ \min_{i\in I}\theta_i\Bigr).
\]
This is a continuous function on $M$, and its restriction to any orbit
in $M$ is a finite minimum of continuously differentiable functions of
time with bounded derivatives. Hence $t\mapsto w(\varphi_t\xi)$ is
Lipschitz continuous, therefore absolutely continuous and differentiable for
almost every $t$.

\emph{Claim~1: $w>0$ somewhere on $M$.}
Suppose, to the contrary, that $w\le0$ everywhere on $M$. Fix $\xi\in M$
and write $h(t)=h(\varphi_t\xi)$, $\theta_i(t)=\theta_i(\varphi_t\xi)$ and
$w(t)=w(\varphi_t\xi)$. Let $t$ be a time at which $w$ is differentiable.
\begin{itemize}
\item If $w(t)=h(t)/\Delta$, then $h/\Delta-w\ge0$ vanishes at $t$, so
$w'(t)=h'(t)/\Delta$. By \eqref{eq:full-two-environment}, and since $w\le0$
and $\sigma\ge0$,
\[
 w'(t)=e-\frac{e^2}{\Delta}-\frac{\sigma}{2}\,w\ \ge\ e-\frac{e^2}{\Delta}.
\]
\item If $w(t)=\theta_i(t)$ for some $i\in I$, then similarly
$w'(t)=\theta_i'(t)$. Since $\theta_i=w\le0$, we have $\sinh(2\theta_i)\le0$ and
\[
 w'(t)=e-d_i\sinh(2\theta_i)\ \ge\ e\ \ge\ e-\frac{e^2}{\Delta}.
\]
\end{itemize}
In both cases $w'(t)\ge (e-e^2/\Delta)(\varphi_t\xi)$ at almost every
$t$. Since $t\mapsto w(\varphi_t\xi)$ is absolutely continuous, it is the
integral of its derivative, and hence, for every $T>0$,
\[
 w(\varphi_T\xi)-w(\xi)\ge\int_0^T\Bigl(e-\frac{e^2}{\Delta}\Bigr)(\varphi_t\xi)\,\dd t.
\]
We integrate this inequality over $\xi\in M$ with respect to $\nu$. By
\eqref{eq:invariance-functions} with $G=w$, the left side integrates to
$\int_M w\circ\varphi_T\,\dd\nu-\int_M w\,\dd\nu=0$. On the right side,
Fubini's theorem and \eqref{eq:invariance-functions} with $G=e-e^2/\Delta$ give
\[
 \int_M\!\int_0^T\Bigl(e-\frac{e^2}{\Delta}\Bigr)(\varphi_t\xi)\,\dd t\,\dd\nu(\xi)
 =\int_0^T\Bigl\langle e-\frac{e^2}{\Delta}\Bigr\rangle\,\dd t
 =T\Bigl\langle e-\frac{e^2}{\Delta}\Bigr\rangle .
\]
Therefore $0\ge T\langle e-e^2/\Delta\rangle$, which contradicts
\eqref{eq:full-two-positive-input-average}. This proves Claim~1.

\emph{Claim~2: at a maximum point of $w$, all of $h,e,\theta_i$ are positive.}
By Claim~1, $\max_Mw>0$; let $\xi\in M$ be a point where it is attained.
Then $h(\xi)/\Delta\ge w(\xi)>0$ and $\theta_i(\xi)\ge w(\xi)>0$ for every
$i\in I$. Suppose $e(\xi)\le0$. Then $\Delta-e(\xi)\ge\Delta>0$, so $e(\Delta-e)\le0$
at $\xi$. Since
$\sigma>0$ and $h>0$ at $\xi$, \eqref{eq:full-two-environment} and
\eqref{eq:full-two-filters} give, at $\xi$,
\[
 h'=-\frac{\sigma}{2}h+e(\Delta-e)<0,\qquad
 \theta_i'=e-d_i\sinh(2\theta_i)<0\quad\text{for every }i\in I.
\]
Thus $h/\Delta$ and every $\theta_i$ are strictly decreasing at time $0$ along
the orbit through $\xi$. For sufficiently small $\tau>0$, each of them is
therefore larger at $\varphi_{-\tau}\xi$ than at $\xi$, where it is at least
$w(\xi)$. Hence $w(\varphi_{-\tau}\xi)>w(\xi)=\max_Mw$. This is impossible,
because $\varphi_{-\tau}\xi\in M$ by invariance of $M$. Thus $e(\xi)>0$.
\end{proof}

\subsection{Propagating the sign pattern to all of $M$}

In this subsection, $I$ denotes an arbitrary nonempty subset of
$\{1,\ldots,N\}$, and states are written
$\xi=(x_1,y_1,\ldots,x_N,y_N)\in\R_{\ge0}^{2N}$. Let
\[
 \mathcal S_I=\bigl\{\xi\in\R_{\ge0}^{2N}:\ x_j=y_j=0\text{ for every }j\notin I\bigr\}
\]
be the set of states in which no species outside $I$ is present. By
Lemma~\ref{lem:bounds}, $\mathcal S_I$ is forward invariant. Define the
subsets
\begin{align*}
 \mathcal U_I&=\{\xi\in\mathcal S_I:\ h(\xi)>0,\ e(\xi)>0,\ \text{and }x_i>y_i\text{ for every }i\in I\},\\
 \mathcal R_I&=\{\xi\in\mathcal S_I:\ h(\xi)\ge0,\ e(\xi)\ge0,\ \text{and }x_i\ge y_i\text{ for every }i\in I\}.
\end{align*}
For $\xi\in\mathcal R_I$ we have $0\le e(\xi)\le\Delta$, since
$\Delta-e=\frac12\sum_{i\in I}(x_i-y_i)\ge0$ on $\mathcal S_I$.

\begin{lemma}\label{lem:full-two-sector}
\textup{(a)} The set $\mathcal U_I$ is forward invariant.

\textup{(b)} Every minimal set $M\ne\{0\}$ of \eqref{eq:full-two-system} with set of present species $I$
satisfies $M\subset\mathcal R_I$, and in fact
\begin{equation}\label{eq:strict-sector}
 e>0\quad\text{and}\quad x_i>y_i\ (\text{equivalently }\theta_i>0)
 \text{ for every }i\in I,\qquad\text{at every point of }M.
\end{equation}
\end{lemma}
\begin{proof}
(a) Let a solution start in $\mathcal U_I$, and let
$t_1\in(0,\infty]$ be the supremum of the times $t$ for which the solution
lies in $\mathcal U_I$ on $[0,t)$. Suppose $t_1<\infty$. By continuity,
the solution lies in $\mathcal R_I$ on $[0,t_1]$, and at least one of the
quantities $h$, $e$, and $x_i-y_i$ with $i\in I$ vanishes at $t_1$. On
$[0,t_1]$ we have $e\ge0$, $\Delta-e\ge0$, $h\ge0$ and $x_i-y_i\ge0$, so
\eqref{eq:full-two-environment}, \eqref{eq:e-equation} and
\eqref{eq:full-two-difference} give
\begin{align*}
 h'&\ge-\tfrac12\sigma\,h,\\
 e'&\ge-\tfrac12\sigma\,e,\\
 (x_i-y_i)'&\ge-(h+2d_i)(x_i-y_i).
\end{align*}
Each of these has the form $u'\ge-\beta(t)u$ with $\beta$ continuous, so
$\bigl(u\exp\int_0^t\beta\bigr)'\ge0$ and therefore
$u(t)\ge u(0)\exp(-\int_0^t\beta)>0$ on $[0,t_1]$. Thus none of the
quantities vanishes at $t_1$, a contradiction. Hence $t_1=\infty$.

(b) By Lemma~\ref{lem:full-two-augmented-minimum}, there is a point
$\xi_0\in M\cap\mathcal U_I$. By (a) its forward orbit stays in
$\mathcal U_I$, and by Lemma~\ref{lem:minimal-facts}(b) this orbit is dense in
$M$. Since $\mathcal R_I$ is closed and contains $\mathcal U_I$, we get
$M\subset\mathcal R_I$.

Now we prove \eqref{eq:strict-sector}. First, $e>0$ on $M$. Suppose $e(\xi)=0$
for some $\xi\in M$. Then $e|_M\ge0$ attains its minimum at $\xi$, so
$e'(\xi)=0$ by Lemma~\ref{lem:minimal-facts}(c). But at $e=0$ we have
$\sum_{i\in I}(x_i-y_i)=2\Delta$, so by \eqref{eq:e-equation}
and $h\ge0$, $x_i\ge y_i$,
\[
 e'=h\Delta+\sum_{i\in I}d_i(x_i-y_i)\ \ge\ 2\Delta\min_{i\in I}d_i>0,
\]
a contradiction. Second, suppose $x_i=y_i$ at some $\xi\in M$. Then
$x_i-y_i\ge0$ attains its minimum at $\xi$, so its derivative vanishes
there. But by \eqref{eq:full-two-difference}, the derivative equals
$e\,s_i>0$ (we just proved $e>0$, and $s_i>0$ on $M$ by
Lemma~\ref{lem:positivity-on-M}). This contradiction proves
\eqref{eq:strict-sector}.
\end{proof}

\subsection{No coexistence}

We now compare two present species. The slower species must have the larger
patch ratio, which forces its relative total density to increase without
bound. This is impossible on a compact set and proves the non-existence of species.
\begin{proposition}\label{prop:full-two-no-coexistence}
Every minimal set $M\ne\{0\}$ of \eqref{eq:full-two-system} contains
exactly one present species.
\end{proposition}
\begin{proof}
By Lemma~\ref{lem:positivity-on-M}, $I\ne\emptyset$. Suppose $I$ contains
two species $i,j$ with $d_i<d_j$. By \eqref{eq:strict-sector}, $e>0$ and
$\theta_i,\theta_j>0$ on $M$.

\emph{Step 1: $\theta_i>\theta_j$ on $M$.}
The continuous function $\theta_i-\theta_j$ attains its minimum on the
compact set $M$ at some $\xi$. By Lemma~\ref{lem:minimal-facts}(c), its
derivative along the orbit vanishes at $\xi$. Suppose that
$\theta_i(\xi)\le\theta_j(\xi)$. Since $\theta_i(\xi)>0$ by
\eqref{eq:strict-sector}, we have $0<\theta_i(\xi)\le\theta_j(\xi)$. By
\eqref{eq:full-two-filters} and the monotonicity of $\sinh$, at $\xi$,
\[
 (\theta_i-\theta_j)'
 =d_j\sinh(2\theta_j)-d_i\sinh(2\theta_i)
 \ge d_j\sinh(2\theta_i)-d_i\sinh(2\theta_i)
 =(d_j-d_i)\sinh(2\theta_i)>0,
\]
contradicting that the derivative is $0$. Hence $\theta_i>\theta_j$
at every point of $M$.

\emph{Step 2: unbounded growth of the ratio.}
By \eqref{eq:full-two-filters},
\[
 \left(\log\frac{s_i}{s_j}\right)'
 =e\bigl(\tanh\theta_i-\tanh\theta_j\bigr)>0\qquad\text{on }M.
\]
The right side is continuous and strictly positive on the compact set $M$, so
it is bounded below by some $c>0$. Along any orbit in $M$ this gives
\[
 \log\frac{s_i(t)}{s_j(t)}\ge\log\frac{s_i(0)}{s_j(0)}+ct\qquad\text{for every }t\ge0.
\]
However, $s_i,s_j$ are bounded above and below by positive constants on
$M$ (Lemma~\ref{lem:positivity-on-M}), so the left side is bounded in
$t$. This is a contradiction.
\end{proof}

\section{Persistence and global convergence}\label{sec:convergence}

Proposition~\ref{prop:full-two-no-coexistence} does not yet identify the
$\omega$-limit set of an arbitrary solution, because it says nothing about
minimal sets contained in the boundary where the slowest species is absent.
We first prove that the slowest viable species stays uniformly away from
extinction. The following general lemma converts a positive averaged
growth rate on the extinction boundary into uniform persistence.

\begin{lemma}\label{lem:fulltp-scalar-persistence}
Let $\Phi_t$ be a continuous semiflow on a compact set $K$ with
$\Phi_t(K)\subset K$ for all $t\ge0$. Suppose $v:K\to[0,\infty)$ and
$f:K\to\R$ are continuous, and along every trajectory
$v'=vf$, i.e.\ $v(\Phi_t\xi)=v(\xi)\exp\int_0^tf(\Phi_\tau\xi)\,\dd\tau$.
Let $K_0=\{v=0\}$, assume $K_0$ is nonempty with $\Phi_t(K_0)\subset K_0$, and
\[
 \int_{K_0} f\,\dd\mu>0
\]
for every $\Phi$-invariant Borel probability measure $\mu$ on $K_0$. Then
there is $\eta>0$ such that every $\xi\in K$ with $v(\xi)>0$ satisfies
$\liminf_{t\to\infty}v(\Phi_t\xi)\ge\eta$.
\end{lemma}
\begin{proof}
Let $\mathcal M$ be the set of invariant Borel probability measures on $K_0$;
it is nonempty by Theorem~\ref{thm:krylov-bogolyubov}. Put
$\delta=\inf_{\mu\in\mathcal M}\int f\,\dd\mu$. We claim that $\delta>0$.
Choose $\mu_n\in\mathcal M$ with $\int f\,\dd\mu_n\to\delta$. Passing to a
subsequence, $\mu_n$ converges weakly to a Borel probability measure $\mu$ on
$K_0$. For every continuous $\psi:K_0\to\R$ and every $\tau\ge0$, the function
$\psi\circ\Phi_\tau$ is continuous, so
\[
 \int_{K_0}\psi\circ\Phi_\tau\,\dd\mu
 =\lim_{n\to\infty}\int_{K_0}\psi\circ\Phi_\tau\,\dd\mu_n
 =\lim_{n\to\infty}\int_{K_0}\psi\,\dd\mu_n=\int_{K_0}\psi\,\dd\mu .
\]
The left side equals $\int_{K_0}\psi\,\dd(\mu\circ\Phi_\tau^{-1})$. Thus the
Borel probability measures $\mu\circ\Phi_\tau^{-1}$ and $\mu$ have the same
integral against every continuous function on $K_0$. By the uniqueness part of
the Riesz representation theorem, $\mu\circ\Phi_\tau^{-1}=\mu$. As $\tau\ge0$
is arbitrary, $\mu\in\mathcal M$. Since $f$ is continuous,
$\int_{K_0} f\,\dd\mu=\lim_n\int_{K_0} f\,\dd\mu_n=\delta$, and therefore
$\delta>0$ by assumption.

\emph{Step 1: uniform finite-time averages on $K_0$.}
We claim there is $T>0$ such that
\begin{equation}\label{eq:fulltp-boundary-average}
 \frac1T\int_0^T f(\Phi_t\xi)\,\dd t\ge\frac{\delta}{2}
 \qquad\text{for every }\xi\in K_0.
\end{equation}
Otherwise there are $\xi_n\in K_0$ and $T_n\to\infty$ for which the left side
is less than $\delta/2$. Since $K_0$ is forward invariant, $\Phi$ restricts to
a continuous semiflow on the compact metric space $K_0$. Let
$\mu_n=\mu_{T_n}^{\xi_n}$ be the occupation measures on $K_0$ defined in
Section~\ref{sec:prelim-minimal}. By \eqref{eq:occupation-integral},
$\int_{K_0}f\,\dd\mu_n<\delta/2$. By Theorem~\ref{thm:krylov-bogolyubov},
after passing to a subsequence, $\mu_n$ converges weakly to an invariant Borel
probability measure $\mu$ on $K_0$. But $\int f\,\dd\mu=\lim\int f\,\dd\mu_n\le\delta/2<\delta$, contradicting the
definition of $\delta$.

\emph{Step 2: a neighbourhood of $K_0$.}
Fix $T$ as in Step~1 and put $c=T\delta/4$. Define
$F(\xi)=\int_0^Tf(\Phi_t\xi)\,\dd t$ for $\xi\in K$. Since $f$ and
$(t,\xi)\mapsto\Phi_t\xi$ are continuous and $[0,T]$ is compact, $F$ is
continuous on $K$. By \eqref{eq:fulltp-boundary-average},
$F(\xi)\ge T\delta/2$ for every $\xi\in K_0$, and $T\delta/2>c$.
We claim that there is $\varepsilon>0$ such that $F(\xi)>c$ for every
$\xi\in K$ with $v(\xi)\le\varepsilon$. Otherwise there are $\xi_n\in K$ with
$v(\xi_n)\le1/n$ and $F(\xi_n)\le c$. Since $K$ is compact, a subsequence
converges to some $\xi\in K$. By continuity of $v$ and $F$, we have $v(\xi)=0$
and $F(\xi)\le c$. Thus $\xi\in K_0$ and $F(\xi)\le c<T\delta/2$, which
contradicts \eqref{eq:fulltp-boundary-average}. Hence
\[
 v(\xi)\le\varepsilon\ \Longrightarrow\ \int_0^Tf(\Phi_t\xi)\,\dd t\ge c.
\]

\emph{Step 3: discrete-time bound.}
Choose $L\ge0$ with $f\ge-L$ on $K$. Take $\xi\in K$ with $v(\xi)>0$ and write
$v_n=v(\Phi_{nT}\xi)>0$. The formula $v(\Phi_t\xi)=v(\xi)\exp\int_0^tf$ gives
\[
 v_{n+1}\ge e^{c}v_n\ \text{ if }v_n\le\varepsilon,\qquad
 v_{n+1}\ge v_ne^{-LT}>\varepsilon e^{-LT}\ \text{ if }v_n>\varepsilon .
\]
Put $a=\varepsilon e^{-LT}\le\varepsilon$. If $v_n<a$, then
$v_{n+1}\ge e^cv_n$, so $v_n$ grows geometrically and exceeds $a$ at some
step. Once $v_n\ge a$, both alternatives give $v_{n+1}\ge a$. Hence
$v_n\ge a$ for all large $n$. For $nT\le t\le(n+1)T$ we have
$v(\Phi_t\xi)\ge v_ne^{-LT}$, so
$\liminf_{t\to\infty}v(\Phi_t\xi)\ge ae^{-LT}=\varepsilon e^{-2LT}=:\eta$.
The constant $\eta$ depends only on $K,f,v$ and not on the trajectory.
\end{proof}

We apply this lemma after replacing the pair $(x_k,y_k)$ of the slowest species by
its total density and its fraction in the first patch. At zero total density,
the fraction records the direction from which the species invades, so that the
per-capita growth rate remains defined on the extinction boundary.

\begin{proof}[Proof of Theorem~\ref{thm:full-two-patch}]
Fix a nonzero initial state $\xi_0=(x_1(0),y_1(0),\ldots,x_N(0),y_N(0))\in\R_{\ge0}^{2N}$
and let
\[
 I=\bigl\{i\in\{1,\ldots,N\}:\ x_i(0)+y_i(0)>0\bigr\}
\]
be the set of species present at time $0$. Since $\xi_0\ne0$, the set $I$ is
nonempty. Let $k=\min I$, as in Theorem~\ref{thm:full-two-patch}. By
Lemma~\ref{lem:bounds}, $x_j(t)=y_j(t)=0$ for every $j\notin I$ and every
$t\ge0$, and $x_i(t),y_i(t)>0$ for every $i\in I$ and every $t>0$. Hence the
solution lies in the set $\mathcal S_I$ of Section~\ref{sec:minimal}, and it
suffices to consider \eqref{eq:full-two-system} for the species in $I$.
Fix $B>2\max\{r_+,0\}$ as in Lemma~\ref{lem:bounds}.

\medskip
\noindent\textbf{Case 1: $\kappa(d_k)\le0$.}
For each $i\in I$, let $(c_{i,+},c_{i,-})$ be a strictly positive eigenvector of
the symmetric matrix $A(d_i;r_+,r_-)$ for its largest eigenvalue $\kappa(d_i)$,
normalized by $c_{i,+}+c_{i,-}=1$. Since the matrix is symmetric, this is
also a left eigenvector. Put $V_i=c_{i,+}x_i+c_{i,-}y_i$. Since the
total density in each patch is at least the density of species $i$ there, we have
\begin{align*}
 V_i'
 &=\kappa(d_i)V_i
       -c_{i,+}x_i\sum_{j\in I}x_j
       -c_{i,-}y_i\sum_{j\in I}y_j\\
 &\le \kappa(d_i)V_i-c_{i,+}x_i^2-c_{i,-}y_i^2
 \le \kappa(d_i)V_i-V_i^2.
\end{align*}
The last inequality is the weighted Cauchy--Schwarz inequality
$V_i^2\le(c_{i,+}+c_{i,-})(c_{i,+}x_i^2+c_{i,-}y_i^2)$.
Because $\kappa$ is strictly decreasing and $d_i\ge d_k$, we have
$\kappa(d_i)\le\kappa(d_k)\le0$ for all $i\in I$. Consequently
$V_i'\le-V_i^2$, and therefore
\[
 0\le V_i(t)\le\frac{V_i(0)}{1+tV_i(0)}\longrightarrow0.
\]
Since $V_i=c_{i,+}x_i+c_{i,-}y_i$ with $c_{i,+},c_{i,-}>0$, we have
$0\le x_i\le V_i/c_{i,+}$ and $0\le y_i\le V_i/c_{i,-}$. Hence
$x_i(t),y_i(t)\to0$ for every $i\in I$.
This covers the threshold case $\kappa(d_k)=0$.

\medskip
\noindent\textbf{Case 2: $\kappa(d_k)>0$.}
We argue by induction on $|I|$. The case $|I|=1$ is
Lemma~\ref{lem:scalar-alternative}. Assume the theorem holds (for the same
$r_\pm$) for all initial states with fewer than $|I|$ present species.
The inductive argument has five steps.

\medskip
\noindent\textbf{Step 1: extension to the extinction boundary.}
Introduce new variables for species $k$,
\[
 s=x_k+y_k,\qquad p=\frac{x_k}{x_k+y_k},
 \qquad x_k=sp,\quad y_k=s(1-p).
\]
Thus $s=s_k$ is the total density of species $k$ and $p$ its fraction in the
first patch. Since $x_k,y_k\ge0$, we have $0\le p\le1$. Where $x_k,y_k>0$, we have
$2p-1=\tanh\theta_k$ with $\theta_k$ as in \eqref{eq:full-two-coordinates}.
The variable $\theta_k$ is unbounded near states at which exactly one of
$x_k,y_k$ vanishes, whereas $p$ stays in the compact interval $[0,1]$. For $s>0$, a direct computation using \eqref{eq:growth-rates}
gives
\begin{equation}\label{eq:fulltp-boundary-lift}
 s'=s\,f,\qquad f:=-h+e(2p-1),\qquad
 p'=d_k(1-2p)+2e\,p(1-p).
\end{equation}
(Indeed, $s'=-hs+e(x_k-y_k)$ and $x_k-y_k=s(2p-1)$; and
$p'=\frac{x_k'}{s}-p\frac{s'}{s}=d_k(1-2p)+p(-h+e)-p\,f
=d_k(1-2p)+2ep(1-p)$.)
By \eqref{eq:growth-rates}, $f=p(-h+e)+(1-p)(-h-e)$ is the average of the
per-capita growth rates in the two patches, weighted by the fractions $p$ and
$1-p$ of species $k$ in these patches.
Here $h$ and $e$ are given by \eqref{eq:full-two-coordinates}, with
$x_k,y_k$ replaced by $sp,s(1-p)$, that is,
\begin{align*}
 h&=\frac12\Bigl(s+\sum_{j\in I\setminus\{k\}}(x_j+y_j)-r_+-r_-\Bigr),\\
 e&=\Delta-\frac12\Bigl(s(2p-1)+\sum_{j\in I\setminus\{k\}}(x_j-y_j)\Bigr).
\end{align*}
Thus $h$ and $e$, and hence $f$, are polynomial functions of
$\bigl(s,p,(x_j,y_j)_{j\in I\setminus\{k\}}\bigr)$. The equations of the species
$j\in I\setminus\{k\}$ are those of \eqref{eq:full-two-system}, with the same
substitution. The right sides of \eqref{eq:fulltp-boundary-lift} and of these
equations are polynomials in $(s,p,x_j,y_j)$, so they define a smooth
system, the \emph{extended system}, on the whole set $s\ge0$. The solution under
consideration has $s(t)>0$ for every $t>0$, so it never reaches $\{s=0\}$.
The states with $s=0$ are added because Lemma~\ref{lem:fulltp-scalar-persistence}
requires the growth rate $f$ to be continuous on a compact set that contains
the extinction boundary.

At $p=0$ and $p=1$, $p'$ equals $d_k>0$ and $-d_k<0$ respectively, so
$0\le p\le1$ is forward invariant. The set $\{s=0\}$ is invariant since
$s'=sf$. The computation of $\sigma'$ in the proof of
Lemma~\ref{lem:bounds} is a polynomial identity in the extended variables
(because $s'=x_k(r_+-\sum x)+y_k(r_--\sum y)$), so the same inequality
$\sigma'\le r_+\sigma-\frac12\sigma^2$ holds. The state of the extended system is
\[
 \zeta=\bigl(s,\,p,\,(x_j,y_j)_{j\in I\setminus\{k\}}\bigr)
 \in[0,\infty)\times[0,1]\times\R_{\ge0}^{2(|I|-1)} .
\]
Thus species $k$ is described by $(s,p)$ in place of $(x_k,y_k)$, the other
species in $I$ by their densities $(x_j,y_j)$, and the species outside $I$,
which are absent, do not appear. Therefore the set
\[
 K=\Bigl\{\zeta\in[0,\infty)\times[0,1]\times\R_{\ge0}^{2(|I|-1)}:\
 s+\sum_{j\in I\setminus\{k\}}(x_j+y_j)\le B\Bigr\}
\]
is compact and forward invariant. The map
\[
 \pi\bigl(s,p,(x_j,y_j)_{j\in I\setminus\{k\}}\bigr)
 =\bigl(sp,\,s(1-p),\,(x_j,y_j)_{j\in I\setminus\{k\}}\bigr)
\]
sends solutions of the extended system to solutions of
\eqref{eq:full-two-system} for the species in $I$, with $(x_k,y_k)=(sp,s(1-p))$.
It is injective on $\{s>0\}$, and it maps all states with $s=0$ and the same
$(x_j,y_j)_{j\in I\setminus\{k\}}$, whatever the value of $p\in[0,1]$, to the
single state with $x_k=y_k=0$. Since $x_k(t)+y_k(t)>0$ for $t>0$, the original
solution has a unique preimage under $\pi$ for $t>0$. This preimage is a
solution of the extended system with $s(t)>0$ for $t>0$, and it enters $K$ in
finite time. The extinction boundary
$K_0=\{\zeta\in K:\ s=0\}$ is forward invariant.

\medskip
\noindent\textbf{Step 2: dynamics and invariant measures on the extinction boundary.}
Lemma~\ref{lem:fulltp-scalar-persistence} requires information on every
invariant probability measure on $K_0$. We obtain it by determining the
long-time behaviour of every trajectory of the extended system that starts in
$K_0$. These trajectories have $x_k=y_k=0$ and are different from the solution
under consideration, but the extended system assigns them the additional
coordinate $p$.

On $K_0$ the variables $(x_j,y_j)_{j\in I\setminus\{k\}}$ solve exactly the
system \eqref{eq:full-two-system} for the species $j\in I\setminus\{k\}$,
i.e.\ a community with fewer than $|I|$ species. By the induction hypothesis,
each such solution converges either to the trivial state $E_0$ or to an
equilibrium $E_m$ with $m\in I\setminus\{k\}$ and $\kappa(d_m)>0$. In
particular $h(t)\to h_*$ and $e(t)\to e_*$, where $h_*,e_*$ are the values of
$h,e$ at that equilibrium.

We now determine the behaviour of $p$. For a constant $e_*$, set $q=2p-1\in[-1,1]$;
the equation $p'=d_k(1-2p)+2e_*p(1-p)$ becomes
$q'=G(q):=-2d_kq+e_*(1-q^2)$ (note that $2p(1-p)=(1-q^2)/2$ and
$q'=2p'$). Since $G(-1)=2d_k>0$ and $G(1)=-2d_k<0$, and the equation $G(q)=0$,
i.e.\ $e_*q^2+2d_kq-e_*=0$ (to be read as $q=0$ if $e_*=0$), has only one solution in
$[-1,1]$, namely
$q_*=\dfrac{e_*}{d_k+\sqrt{d_k^2+e_*^2}}$ (the other root has
modulus larger than $1$), we get
\begin{equation}\label{eq:fulltp-fiber-root}
 p_*=\frac12\left(1+
       \frac{e_*}{d_k+\sqrt{d_k^2+e_*^2}}\right)\in(0,1),
\end{equation}
and $G>0$ on $[-1,q_*)$, $G<0$ on $(q_*,1]$. Hence every solution of the
constant-input equation converges to $p_*$.

Now let $e(t)\to e_*$. Fix $\varepsilon>0$ and let $t_\varepsilon$ be such that
$e_*-\varepsilon\le e(t)\le e_*+\varepsilon$ for $t\ge t_\varepsilon$. Since
$2p(1-p)\ge0$ on $[0,1]$, the right side of the $p$-equation is bounded
between the right sides of the constant-input equations with
$e_*-\varepsilon$ and $e_*+\varepsilon$. The scalar comparison principle
therefore sandwiches $p(t)$, $t\ge t_\varepsilon$, between the solutions of these
two autonomous equations started at $p(t_\varepsilon)$. These converge to
$p_*(e_*-\varepsilon)$ and $p_*(e_*+\varepsilon)$, given by
\eqref{eq:fulltp-fiber-root}. Therefore
\[
 p_*(e_*-\varepsilon)\le\liminf p(t)\le\limsup p(t)\le p_*(e_*+\varepsilon).
\]
Since $p_*$ is continuous in $e_*$, letting $\varepsilon\downarrow0$ gives
$p(t)\to p_*(e_*)$.

We now collect the possible limits. Let $\mathcal Q$ be the set of equilibria
$z=(x_j,y_j)_{j\in I\setminus\{k\}}$ of \eqref{eq:full-two-system} for the
species in $I\setminus\{k\}$ that occur as limits above, namely the trivial
state and the equilibria in which a single species $m\in I\setminus\{k\}$ with
$\kappa(d_m)>0$ is at $U_{d_m}$. The set $\mathcal Q$ is finite. For
$z\in\mathcal Q$, let $h_*(z)$ and $e_*(z)$ be the values of $h$ and $e$ at the
state $(s,z)$ with $s=0$, which do not depend on $p$, and let $p_*(z)$ be given
by \eqref{eq:fulltp-fiber-root} with $e_*=e_*(z)$. Define the finite set
\[
 \mathcal F=\bigl\{\bigl(0,\,p_*(z),\,z\bigr):\ z\in\mathcal Q\bigr\}\subset K_0 .
\]
By the two preceding paragraphs, every trajectory in $K_0$ converges to a point
of $\mathcal F$.
Now let $\mu$ be an invariant probability measure on $K_0$. Put
$G(\xi)=\operatorname{dist}(\xi,\mathcal F)$ for $\xi\in K_0$. The function $G$
is continuous and bounded on the compact set $K_0$. By
\eqref{eq:invariance-functions}, for every $t\ge0$,
\[
 \int_{K_0}G\,\dd\mu=\int_{K_0}G\circ\Phi_t\,\dd\mu .
\]
For every $\xi\in K_0$, the trajectory $\Phi_t\xi$ converges to a point of
$\mathcal F$, so $G(\Phi_t\xi)\to0$ as $t\to\infty$. Moreover,
$0\le G\circ\Phi_t\le\max_{K_0}G$ for every $t\ge0$. By the dominated convergence
theorem, the right side of the last display tends to $0$ as $t\to\infty$. Since
the left side does not depend on $t$, we obtain $\int_{K_0}G\,\dd\mu=0$. Since $G\ge0$, it follows that
$\mu(\{G>0\})=0$. The set $\mathcal F$ is finite, hence closed, so a point
$\xi\in K_0$ satisfies $G(\xi)=0$ if and only if $\xi\in\mathcal F$. Therefore
$\mu(\mathcal F)=\mu(\{G=0\})=1$. In other words, every invariant probability
measure on $K_0$ is a convex combination of the unit point masses at the
points of $\mathcal F$.

\medskip
\noindent\textbf{Step 3: uniform persistence of species $k$.}
Fix $z=(x_j,y_j)_{j\in I\setminus\{k\}}\in\mathcal Q$ and put
$\zeta_z=(0,p_*(z),z)\in\mathcal F$. Write $p_*=p_*(z)$, $e_*=e_*(z)$ and
$b_\pm=-h_*(z)\pm e_*(z)$. Since $s=0$ at $\zeta_z$, \eqref{eq:growth-rates}
gives
\[
 b_+=r_+-\sum_{j\in I\setminus\{k\}}x_j,\qquad
 b_-=r_--\sum_{j\in I\setminus\{k\}}y_j ,
\]
which are the per-capita growth rates in the two patches at the equilibrium
$z$. Since $s'=sf$, the value $f(\zeta_z)$ is the exponential growth rate of
species $k$ at small density near $z$ when its distribution between the two
patches is $(p_*,1-p_*)$. We claim that
\begin{equation}\label{eq:f-invasion-eigenvalue}
 f(\zeta_z)=\Lambda(d_k;b_+,b_-),
\end{equation}
that is, $f(\zeta_z)$ is the invasion eigenvalue of species $k$ at $z$. Put
$v=(p_*,1-p_*)^T$ and $A=A(d_k;b_+,b_-)$. By \eqref{eq:fulltp-boundary-lift},
$f(\zeta_z)=p_*b_++(1-p_*)b_-$. Since $q_*=2p_*-1$ is a zero of $G$, the
right side of the equation for $p'$ in \eqref{eq:fulltp-boundary-lift} vanishes
at $\zeta_z$, that is, $d_k(1-2p_*)+2e_*p_*(1-p_*)=0$. Since
$b_+-b_-=2e_*$, the first component of $Av-f(\zeta_z)v$ is
\[
 b_+p_*+d_k(1-2p_*)-f(\zeta_z)p_*
 =d_k(1-2p_*)+p_*(1-p_*)(b_+-b_-)
 =d_k(1-2p_*)+2e_*p_*(1-p_*)=0 .
\]
The sum of the two components of $Av$ is $p_*b_++(1-p_*)b_-=f(\zeta_z)$, which
is also the sum of the components of $f(\zeta_z)v$. Hence the second component
of $Av-f(\zeta_z)v$ vanishes as well, and $Av=f(\zeta_z)v$. Since $v$ is a
positive eigenvector of $A$, the Perron--Frobenius property recalled in
Section~\ref{sec:scalar} gives \eqref{eq:f-invasion-eigenvalue}.

We now show that $f(\zeta_z)>0$, considering the two kinds of points of
$\mathcal Q$ separately. If $z$ is the trivial state, then $b_\pm=r_\pm$, and
\eqref{eq:f-invasion-eigenvalue} gives $f(\zeta_z)=\kappa(d_k)>0$. If $z$ is the
equilibrium in which species $m\in I\setminus\{k\}$ is at $U_{d_m}$ and the
others are absent, then $b_\pm=r_\pm-U_{d_m,\pm}$. Since $d_k<d_m$,
Lemma~\ref{lem:equilibria} and \eqref{eq:f-invasion-eigenvalue} give
$f(\zeta_z)>0$. Thus $f>0$ at every point of the finite set $\mathcal F$.

Let $\mu$ be an invariant probability measure on $K_0$. By Step~2,
$\mu(\mathcal F)=1$, so
$\int_{K_0}f\,\dd\mu=\sum_{q\in\mathcal F}\mu(\{q\})f(q)\ge\min_{\mathcal F}f>0$.
Lemma~\ref{lem:fulltp-scalar-persistence} applies to the extended
semiflow on $K$ with $v=s$ and $f$ as above. The original solution
enters $K$ at some finite time and has $s>0$ afterwards, hence
\begin{equation}\label{eq:fulltp-slow-persistence}
 \liminf_{t\to\infty}\bigl(x_k(t)+y_k(t)\bigr)\ge\eta>0.
\end{equation}

\medskip
\noindent\textbf{Step 4: the $\omega$-limit set contains $E_k$.}
Let $\omega$ be the $\omega$-limit set of the original solution; it is
nonempty, compact and invariant, and by
Lemma~\ref{lem:minimal-facts}(a) it contains a minimal set $M$.
By \eqref{eq:fulltp-slow-persistence}, every point of $\omega$, and hence of $M$,
has $x_k+y_k\ge\eta>0$. So $M\ne\{0\}$ and species $k$ is present on $M$.
Proposition~\ref{prop:full-two-no-coexistence} says that $k$ is the only
species present on $M$. Thus every orbit in $M$ is a nonzero solution of the
single-species system \eqref{eq:scalar} with $d=d_k$, and by
Lemma~\ref{lem:scalar-alternative} (recall $\kappa(d_k)>0$) it converges to
$E_k$. Since $M$ is closed, $E_k\in M$. The singleton $\{E_k\}$ is a compact
invariant subset of $M$, so minimality gives $M=\{E_k\}$. Hence
$E_k\in\omega$.

\medskip
\noindent\textbf{Step 5: local asymptotic stability and convergence.}
Consider the system restricted to the species in $I$. The linearization at
$E_k$ is block triangular: the equation of an absent species $j$ is
$x_j'=d_j(y_j-x_j)+x_j(r_+-\sum x)$, whose derivatives with
respect to the variables of species $k$ vanish at $E_k$ because $x_j=y_j=0$
there (and similarly for $y_j$). Hence the eigenvalues of the linearization are
those of the resident block together with those of the invasion matrices
of the species $j\in I\setminus\{k\}$.

\emph{Resident block.} Write $U=U_{d_k}$. The resident block is
\[
 J_k=
 \begin{pmatrix}
 r_+-2U_{+}-d_k&d_k\\
 d_k&r_--2U_{-}-d_k
 \end{pmatrix}.
\]
The equilibrium equations $(r_+-d_k-U_+)U_++d_kU_-=0$ and
$d_kU_++(r_--d_k-U_-)U_-=0$ give
\[
 J_k\begin{pmatrix}U_{+}\\ U_{-}\end{pmatrix}
 =-\begin{pmatrix}U_{+}^2\\ U_{-}^2\end{pmatrix}.
\]
The matrix $J_k$ is symmetric with positive off-diagonal entries, so its largest
eigenvalue $\lambda$ has an eigenvector $\ell>0$. Taking the inner product of
the last display with $\ell$ gives
$\lambda\,\ell\cdot U=-(\ell_+U_+^2+\ell_-U_-^2)<0$, so $\lambda<0$ and both
eigenvalues of $J_k$ are negative.

\emph{Invasion blocks.} For $j\in I\setminus\{k\}$ we have $d_j>d_k$, so by
Lemma~\ref{lem:equilibria} the largest eigenvalue of the (symmetric) invasion
matrix of species $j$ at $E_k$ is negative; hence both its eigenvalues are
negative.

Therefore all eigenvalues of the linearization at $E_k$ (on the face of the
species in $I$) have negative real part, and $E_k$ is locally asymptotically
stable on that face. Since $E_k\in\omega$, the solution enters the basin of
attraction of $E_k$ at some finite time, and then converges to $E_k$. This means
$(x_k,y_k)\to U_{d_k}$ and $(x_j,y_j)\to0$ for $j\in I\setminus\{k\}$; species
not in $I$ are identically zero. This completes the induction and the proof.
\end{proof}

% \section{Scope and necessary assumptions}\label{sec:scope}

% Theorem~\ref{thm:full-two-patch} requires both positive dispersal rates and
% unequal patch resources. The following equilibria show why these
% conditions cannot simply be dropped.

% \begin{remark}
% Suppose $N\ge2$ and $r_+>r_->0$, take $d_1=0$, and choose $c_2,\ldots,c_N>0$
% with $\sum_{j=2}^N c_j<r_-$. Then
% \[
%  (x_1,y_1)=\left(r_+-\sum_{j=2}^N c_j,\,
%                        r_--\sum_{j=2}^N c_j\right),
%  \qquad (x_j,y_j)=(c_j,c_j)\quad\text{for }j\ge2
% \]
% is a coexistence equilibrium. Indeed, the total density equals the resource
% in each patch, so each per-capita growth rate $r_\pm-\sum$ vanishes; the
% sedentary species has no dispersal term, and every other species is
% spatially constant, so its dispersal terms vanish. This is the
% zero-dispersal degeneracy described in \cite[Remark 2.1]{CantrellCosnerLou}.
% \end{remark}

% \begin{remark}
% If both resources equal a positive constant $r_0$, every state
% $(x_i,y_i)=(c_i,c_i)$ with $c_i\ge0$ and $\sum_i c_i=r_0$ is an
% equilibrium, regardless of the positive dispersal rates. Thus resource
% heterogeneity is essential for strict exclusion.
% \end{remark}

% \begin{remark}
% The proof uses the fact that two patches have a single independent spatial
% contrast, which is encoded in the scalar quantities $e$ and $\theta_i$. In
% particular, the strict ordering of the scalar patch ratios $\theta_i$ in
% Proposition~\ref{prop:full-two-no-coexistence} is the step for which no
% counterpart is supplied here for habitats with more than two patches.
% \end{remark}

\section*{Statement on use of AI}
The initial proofs of the results are generated by GPT-6 Astra under the author's guidelines. The authors have rewritten and improved the proofs to make them readable.

\end{document}